\documentclass[12pt]{amsart}
\usepackage{geometry}
\usepackage{amsmath,amssymb,amsthm,mathtools}
\usepackage{enumitem}
\usepackage[backref,colorlinks=true,linkcolor=blue,citecolor=blue,urlcolor=blue]{hyperref}

\setlist[itemize]{leftmargin=2em}
\setlist[enumerate]{leftmargin=2em}

\numberwithin{equation}{section}
\numberwithin{figure}{section}

\newtheorem{theorem}{Theorem}[section]
\newtheorem{lemma}[theorem]{Lemma}
\newtheorem{corollary}[theorem]{Corollary}
\theoremstyle{definition}
\newtheorem{problem}[theorem]{Problem}
\theoremstyle{remark}
\newtheorem{remark}[theorem]{Remark}
\numberwithin{equation}{section}

\newcommand{\Cl}{\operatorname{Cl}}
\def \q{\mathfrak{q}}
\def \R{\mathbb{R}}

\begin{document}

\title[Spectral Radius and Topology]{Signless Laplacian Spectral Radius and Topology of Flag Complexes}

\author[Y. Xu]{Yi Xu}
\address{\small School of Mathematical Sciences, Anhui University, Hefei 230601, P. R. China}
\email{yxu123@stu.ahu.edu.cn}
\author [Y.-Z. Fan]{Yi-Zheng Fan*}
\address{\small Center for Pure Mathematics, School of Mathematical Sciences, Anhui University, Hefei 230601, P. R. China}
\email{fanyz@ahu.edu.cn}
\thanks{*Corresponding author. Supported by National Natural Science Foundation of China (No. 12331012).}
	
	

\begin{abstract}
Let $X$ be an $n$-vertex flag complex of dimension $r\ge1$, and let $\q_{r-1}(X)$ be the spectral radius of the $(r-1)$-up signless Laplace operator of $X$.
We show that $\q_{r-1}(X)\le n$, with equality if and only if the $1$-skeleton of $X$ is a complete $(r+1)$-partite graph.
More generally, deleting at most $\lfloor n-\q_{r-1}(X)\rfloor$ vertices from $X$ leaves a pure, balanced, vertex-decomposable induced subcomplex of dimension $r$ that is homotopy equivalent to a wedge of $r$-spheres and whose $h$-vector is given by the face numbers of an explicit flag complex.
In particular, $\q_{r-1}(X)>n-1$ forces $X$ to be Cohen-Macaulay over every field and homotopy equivalent to a wedge of $r$-spheres; when $X$ is pure, both conclusions extend to $\q_{r-1}(X)=n-1$.
Consequently, if $X$ has nonzero reduced homology below dimension $r$, then $\q_{r-1}(X)\le n-1$, with strict inequality when $X$ is pure.
On the other hand, for every fixed $r\ge2$ and $n\ge2r+4$, we construct a pure $r$-dimensional, $r$-down path connected flag complex with nonzero $(r-1)$-st homology and spectral radius $n-1-O_r(n^{-1})$, showing that the threshold $n-1$ cannot be lowered by any fixed positive constant.
Finally, we bound the lower-dimensional Betti numbers of $X$ in terms of attaching links and obtain local-to-global Cohen-Macaulay criteria.
\end{abstract}

\maketitle

\section{Introduction}
Let $G$ be a graph with vertex set $V(G)$.
A \emph{clique} of $G$ is a subset of $V(G)$ inducing a complete subgraph of $G$, and the \emph{clique number} $\omega(G)$ is the maximum size of a clique in $G$.
The \emph{clique complex} $\Cl(G)$ of $G$ is the simplicial complex formed by all cliques of $G$, including the empty set; in particular, $\dim\Cl(G)=r$ if and only if $\omega(G)=r+1$.
A simplicial complex is a \emph{flag complex} if it is the clique complex of some graph.

The spectra of operators associated with $\Cl(G)$ place strong constraints on its topology.
For the usual combinatorial Laplacians, the connection to homology is given by discrete Hodge theory; see Horak and Jost~\cite{HorakJost} and Lim~\cite{Lim}.
Aharoni, Berger, and Meshulam~\cite{ABM} related the smallest eigenvalues of successive higher Laplacians of a flag complex to obtain vanishing criteria for cohomology.
These spectral gap bounds were extended to generalized flag complexes by Lew~\cite{Lew} and to general complexes by Shukla and Yogeshwaran~\cite{ShuklaYogeshwaran}.
Cioab\u{a}, Guo, Ji, and Mim~\cite{CioabaGuoJiMim} investigated higher up-Laplacian spectra and cohomology for clique complexes of several families of strongly regular graphs.

Omitting incidence signs from the boundary and coboundary maps yields the signless Laplace operators, whose spectra have been studied under various combinatorial and homological assumptions.
Chen and Kou~\cite{ChenKou} proved upper bounds on the largest eigenvalue in terms of face degrees and related parameters.
Fan, She, and Zhang~\cite{FanShe} determined the pure complexes without top-dimensional holes that maximize the signless Laplacian spectral radius.
She, Fan, and Song~\cite{SheFanSong} characterized the pure two-dimensional complexes of sufficiently large order maximizing the signless Laplacian spectral radius for each fixed positive second Betti number.
Zhang and Fan~\cite{ZhangFan} studied complexes without $r$-dimensional wheels, while Fan and Zhang~\cite{FanZhangLocal} examined homological conditions on links.
See also~\cite{FWW2025,SWF2025,ZhangSongF} for further work on Laplacians and signless Laplacians of simplicial complexes.

For graphs, spectral extremal problems with a forbidden clique have a long history. Nikiforov~\cite{NikiforovTuran} proved the spectral Tur\'an theorem for the adjacency spectral radius, and He, Jin, and Zhang~\cite{HeJinZhang} obtained sharp bounds for the ordinary signless Laplacian spectral radius in terms of the clique number.
Here we investigate how the signless Laplacian spectral radius of a flag complex restricts its topology, with particular attention to the regime near the maximum spectral radius.

Let $G$ be an $n$-vertex graph with $\omega(G)=r+1$, where $r\ge1$, and set $X=\Cl(G)$.
Let $\q_{r-1}(X)$ denote the spectral radius of the $(r-1)$-up signless Laplace operator of $X$.
We first establish the sharp bound
$$
\q_{r-1}(X)\le n,
$$
with equality if and only if $G$ is a complete $(r+1)$-partite graph (Theorem~\ref{thm:general-order}).
From their join decomposition, the topology of these extremal complexes is immediate; in particular, among complexes with vanishing top-dimensional homology, equality holds precisely when at least one part of the complete $(r+1)$-partite graph is a singleton (Corollary~\ref{cor:hole-free}).

Our main structural theorem relates the spectral deficit $n-\q_{r-1}(X)$ to vertex deletion in $G$.
Theorem~\ref{thm:vertex-deletion} yields a subset $W\subseteq V(G)$ with
$$
|W|\le\left\lfloor n-\q_{r-1}(X)\right\rfloor
$$
such that $X-W$ is a pure, balanced, vertex-decomposable complex of dimension $r$ (and therefore Cohen-Macaulay over every field) that is homotopy equivalent to a wedge of $r$-spheres $S^r$.
Furthermore, the $h$-vector of $X-W$ agrees with the face numbers of an explicit clique complex, whose top entry counts the $r$-spheres (Corollary~\ref{cor:deletion-h-vector}).
When $\q_{r-1}(X)>n-1$, we have $W=\emptyset$ and hence
$$
X\simeq \bigvee_{j=1}^{\beta_r(X;\mathbb R)}S^r
$$
(Corollary~\ref{cor:near-maximum-topology}), where $\beta_i(X;\mathbb F)$ denotes the $i$-th reduced Betti number over a field $\mathbb F$.

For pure flag complexes, these topological conclusions extend to the endpoint $\q_{r-1}(X)=n-1$: any pure $X$ with $\q_{r-1}(X)\ge n-1$ is Cohen-Macaulay over every field and homotopy equivalent to a wedge of $r$-spheres (Theorem~\ref{thm:pure-endpoint}).
The proof reduces the remaining equality case to classifying pure complexes in which every $r$-face has exactly $n-r-2$ down neighbors, forcing
$$
G\cong C_5\vee K_{a_1,\ldots,a_{r-1}},
$$
where $C_5$ is a cycle of length $5$ and $K_{a_1,\ldots,a_{r-1}}$ is a complete $(r-1)$-partite graph with part sizes $a_1,\ldots,a_{r-1}$ (Lemma~\ref{lem:one-exception}; for $r=1$ the multipartite factor is absent and $G\cong C_5$).
Because of the $C_5$ factor, balancedness does not extend to the endpoint $\q_{r-1}(X)=n-1$.

Restoring the vertices of $W$ to $X-W$ one at a time reveals how lower-dimensional homology can arise.
By Mayer-Vietoris sequences, the Betti numbers of $X$ in dimensions $1,\ldots,r-1$ are bounded by those of $\lfloor n-\q_{r-1}(X)\rfloor$ attaching links (Theorem~\ref{thm:link-control}).
Consequently, if $X$ is a pure flag complex whose vertex links are all $s$-Cohen-Macaulay, then $\q_{r-1}(X)>n-s-1$ implies that $X$ is Cohen-Macaulay (Theorem~\ref{thm:local-global-CM}).

These results also give a spectral bound under homological obstructions.
For every field $\mathbb F$,
$$
\widetilde H_k(X;\mathbb F)\ne0\text{ for some }0\le k<r
\quad\Longrightarrow\quad \q_{r-1}(X)\le n-1
$$
(Corollary~\ref{cor:homology-obstruction}), and the inequality is strict when $X$ is pure (Corollary~\ref{cor:pure-homology-obstruction}).
On the other hand, for each $r\ge2$ and $n\ge2r+4$, we construct a pure, $r$-down path connected, $r$-dimensional flag complex with nonzero $(r-1)$-st integer homology and spectral radius $n-1-O_r(n^{-1})$ (Theorem~\ref{thm:pure-sharpness}), showing that the threshold $n-1$ cannot be lowered by any fixed positive constant even within this restricted class.

The link between the spectral radius and topology passes through local vertex replacements in $X$.
Starting from an $r$-face of maximum number of down neighbors, these replacements carve out the induced subcomplex of Theorem~\ref{thm:vertex-deletion}; its homotopy type then follows from Barmak's star-cluster lemma~\cite{Barmak} and the quotient theorem for contractible subcomplexes~\cite{Hatcher}, while its vertex-decomposability and $h$-vector identity follow from the clique-whiskering results of Cook and Nagel~\cite{CookNagel}.
The spectral bound simply limits how many vertices lie outside this replacement structure, and at the endpoint $\q_{r-1}(X)=n-1$ for pure complexes, the same replacement analysis pins down the exceptional join with $C_5$.

The rest of the paper is organized as follows.
Section~\ref{sec:prelim} sets up the topological and spectral notation and collects the preliminary lemmas.
Section~\ref{sec:maximum-deletion} establishes the sharp upper bound on $\q_{r-1}(X)$ and its equality cases, and proves the vertex-deletion theorem together with its homotopy-type and $h$-vector consequences.
Section~\ref{sec:endpoint} extends these topological conclusions to the endpoint $\q_{r-1}(X)=n-1$ for pure flag complexes.
Section~\ref{sec:links} bounds lower-dimensional homology via attaching links and derives local-to-global Cohen-Macaulay criteria.
Finally, Section~\ref{sec:sharpness} presents the sharpness construction and poses a related homological extremal problem.

\section{Preliminaries}\label{sec:prelim}

\subsection{Simplicial complexes, reduced homology, and homotopy}

Throughout the paper, all graphs are finite and simple, and all simplicial complexes are finite. A \emph{simplicial complex} $K$ is a collection of subsets of a finite set $V$ that is closed under inclusion.
The set $V$ is the \emph{vertex set} of $K$, denoted by $V(K)$.
The elements of $K$ are called \emph{faces} of $K$, and the inclusion-maximal faces are called \emph{facets}.
The complex $K$ is \emph{pure} if all its facets have the same dimension.
An \emph{$i$-face} or \emph{$i$-simplex} of $K$ is a face of cardinality $i+1$; we write $S_i(K)$ for the set of all $i$-faces of $K$.
The \emph{dimension} of an $i$-face is $i$, and the \emph{dimension} of $K$ is the maximum dimension of its faces.
In particular, $\emptyset\in K$ has dimension $-1$.
The \emph{$p$-skeleton} $K^{(p)}$ of $K$ is the subcomplex consisting of all faces of dimension at most $p$.
Two $i$-faces $\sigma$ and $\sigma'$ of $K$ are \emph{$i$-down neighbors} if $\sigma\cap\sigma'\in S_{i-1}(K)$.
We say that $K$ is \emph{$i$-down path connected} if for any two $i$-faces $\sigma,\sigma'$ there is a sequence of $i$-faces $\sigma=\sigma_0,\sigma_1,\ldots,\sigma_k=\sigma'$ such that $\sigma_{j-1}$ and $\sigma_j$ are $i$-down neighbors for $j=1,\ldots,k$.

For $U\subseteq V(K)$, the subcomplex of $K$ \emph{induced} by $U$ is $K[U]=\{\tau\in K:\tau\subseteq U\}$.
Write $K-U=K[V(K)\setminus U]$, and abbreviate $K-\{v\}$ to $K-v$ for a vertex $v$.
For a face $\eta\in K$, the \emph{link} and \emph{star} of $\eta$ in $K$ are defined respectively by
$$
\operatorname{lk}_K(\eta)
=\{\tau\in K:\tau\cap\eta=\emptyset,\ \tau\cup\eta\in K\},
\quad
\operatorname{st}_K(\eta)=\{\tau\in K:\tau\cup\eta\in K\}.
$$
When $\eta=\{v\}$, we write $\operatorname{lk}_K(v)$ and $\operatorname{st}_K(v)$.
For two vertex-disjoint complexes $K$ and $L$, their \emph{join} is the complex
$$
K*L=\{\sigma\cup\tau:\sigma\in K,\ \tau\in L\}.
$$

We work with augmented simplicial chains.
Let $R$ be $\mathbb Z$ or a field $\mathbb F$.
Fix an orientation on each face of nonnegative dimension, and let $C_i(K;R)$ be the free $R$-module generated by the oriented $i$-faces.
Set $C_{-1}(K;R)=R$, identifying the empty face with $1$, and set $C_i(K;R)=0$ for $i<-1$.
For $i\ge1$, the \emph{boundary map} $\partial_i:C_i(K;R)\to C_{i-1}(K;R)$ is given by
$$
\partial_i[v_0,\ldots,v_i]
=\sum_{j=0}^i(-1)^j[v_0,\ldots,\widehat v_j,\ldots,v_i],
$$
where $\widehat v_j$ indicates the omission of $v_j$.
Define the augmentation map $\partial_0$ by $\partial_0(\sum_v a_v v)=\sum_v a_v$, and set $\partial_{-1}=0$.
These maps satisfy $\partial_i\partial_{i+1}=0$ and form the augmented chain complex
$$
\cdots \xrightarrow{\partial_{r+1}} C_r(K;R) \xrightarrow{\partial_r} C_{r-1}(K;R)
\to\cdots \xrightarrow{\partial_1} C_0(K;R) \xrightarrow{\partial_0} C_{-1}(K;R) \xrightarrow{\partial_{-1}} 0.
$$
For $i\ge-1$, the \emph{reduced homology groups} and \emph{reduced Betti numbers} of $K$ are
$$
\widetilde H_i(K;R)=\ker\partial_i/\operatorname{im}\partial_{i+1},
\quad
\beta_i(K;\mathbb F)=
\dim_{\mathbb F}\widetilde H_i(K;\mathbb F).
$$
For $i\ge1$, reduced homology agrees with ordinary homology.
If $K$ has at least one vertex, then $\widetilde H_{-1}(K;R)=0$, whereas $\widetilde H_{-1}(\{\emptyset\};R)=R$; all groups in degrees below $-1$ vanish.

We will frequently use the reduced Mayer-Vietoris sequence.

\begin{lemma}[{\cite[Section~2.2]{Hatcher}}]\label{lemma:MV-seq}
Let $K=A\cup B$ be a simplicial complex, where $A$ and $B$ are subcomplexes of $K$.
With coefficients in $\mathbb F$ suppressed, there is a long exact sequence in reduced homology:
\[
\begin{aligned}
\cdots &\longrightarrow \widetilde H_i(A\cap B)
\longrightarrow
\widetilde H_i(A)\oplus\widetilde H_i(B)
\longrightarrow
\widetilde H_i(K) \\
&\longrightarrow
\widetilde H_{i-1}(A\cap B)
\longrightarrow \widetilde H_{i-1}(A)\oplus\widetilde H_{i-1}(B)
\longrightarrow \widetilde H_{i-1}(K)
\longrightarrow \cdots.
\end{aligned}
\]
\end{lemma}

Let $|K|$ denote the geometric realization of $K$.
Homotopy statements refer to geometric realizations, and $\simeq$ denotes homotopy equivalence. The \emph{wedge} $\bigvee_{j=1}^b S^r$ is obtained by identifying one basepoint in each of $b$ copies of $S^r$ (and denotes a single point when $b=0$).
Let $O_n$ be the zero-dimensional complex on $n$ vertices.
Then $S^0$ realizes $O_2$, and when $K$ has at least one vertex, $K*O_2$ realizes the suspension of $|K|$.
A complex $K$ is a \emph{cone} with apex $u$
if $\tau\cup\{u\}\in K$ for every $\tau\in K$.
Cones are contractible and therefore have trivial reduced homology.

\begin{lemma}[Barmak {\cite[Lemma~3.2]{Barmak}}]\label{lem:star-union}
If $K$ is a flag complex and $\sigma\in K$ is a nonempty face,
then its star cluster $\bigcup_{v\in\sigma}\operatorname{st}_K(v)$ is contractible.
\end{lemma}

\begin{lemma}[Hatcher {\cite[Propositions~0.16-0.17]{Hatcher}}]\label{lem:quotient}
Let $L$ be a contractible subcomplex of a finite simplicial complex $K$, with $|L|\ne\emptyset$.
Then the quotient map $|K|\to |K|/|L|$ is a homotopy equivalence.
\end{lemma}

A pure complex $K$ of dimension $d$ is \emph{Cohen-Macaulay} over a field $\mathbb F$ if, for every face $\eta\in K$ (including $\eta=\emptyset$),
\begin{equation}\label{eq:CM-criterion}
\widetilde H_i(\operatorname{lk}_K(\eta);\mathbb F)=0
\quad\text{for all }i<d-|\eta|.
\end{equation}
For an integer $s\ge1$, $K$ is \emph{$s$-Cohen-Macaulay} over $\mathbb F$
if $K-U$ is Cohen-Macaulay over $\mathbb F$ of dimension $d$
for every $U\subseteq V(K)$ with $|U|<s$.
Thus $1$-Cohen-Macaulay means Cohen-Macaulay.

A complex of dimension $d$ is \emph{balanced} if its vertices can be colored with $d+1$ colors so that every face has vertices of distinct colors.
We use vertex-decomposability in the pure sense:
a pure $d$-dimensional complex $K$ is \emph{vertex-decomposable} if it is a
simplex (including the empty simplex $\{\emptyset\}$), or if there is a vertex $v\in V(K)$ such that $K-v$ is pure of dimension $d$ and both $K-v$ and $\operatorname{lk}_K(v)$ are vertex-decomposable.
Pure vertex-decomposable complexes are Cohen-Macaulay over every field~\cite{CookNagel}.

For a nonempty graph $G$, the \emph{independence complex} $\operatorname{Ind}(G)$ consists of all independent subsets of $V(G)$, including the empty set, where an \emph{independent set} is a subset of pairwise nonadjacent vertices of $G$.
Clearly,
$$
\operatorname{Ind}(G)=\operatorname{Cl}(\overline{G}),
$$
where $\overline{G}$ denotes the complement of $G$.

A family $\pi=\{W_1,\ldots,W_t\}$ of pairwise disjoint subsets of $V(G)$ is a \emph{clique vertex-partition} of $G$ if $\bigcup_{i=1}^t W_i=V(G)$ and each nonempty $W_i$ is a clique of $G$ (empty parts are allowed).
Given such a partition $\pi$, define a graph $G^\pi$ by adding new vertices $w_1,\ldots,w_t$ to $G$ and joining $w_i$ to every vertex of $W_i$ for each $i=1,\ldots,t$.

\begin{lemma}[Cook-Nagel {\cite[Theorem~3.3]{CookNagel}}]\label{lem:cook-nagel}
Let $\pi=\{W_1,\ldots,W_t\}$ be a clique vertex-partition of a graph $G$.
Then $\operatorname{Ind}(G^\pi)$ is vertex-decomposable.
\end{lemma}

For a $d$-dimensional complex $K$, write $f_i(K)=|S_i(K)|$, with $f_{-1}(K)=1$ and $f_i(K)=0$ for $i>d$.
Its \emph{$h$-polynomial}~\cite{CookNagel} is defined by
\begin{equation}\label{eq:h-polynomial}
h_K(t)=\sum_{j=0}^{d+1}h_j(K)t^j
=\sum_{j=0}^{d+1}f_{j-1}(K)t^j(1-t)^{d+1-j}.
\end{equation}

\subsection{Coboundary maps and signless Laplace operators}

We now work over $\mathbb R$. The cochain space
$$
C^i(K;\mathbb R)=\operatorname{Hom}_{\mathbb R}
\bigl(C_i(K;\mathbb R),\mathbb R\bigr)
$$
is the dual of $C_i(K;\mathbb R)$, with elementary cochains $\{[\sigma]^*:\sigma\in S_i(K)\}$ forming the dual basis. For $i\ge-1$, the \emph{coboundary map}
$\delta_i:C^i(K;\mathbb R)\to C^{i+1}(K;\mathbb R)$ is
defined by $\delta_i f=f\circ\partial_{i+1}$, that is,
$$
(\delta_i f)([v_0,\ldots,v_{i+1}])
=\sum_{j=0}^{i+1}(-1)^j
f([v_0,\ldots,\widehat v_j,\ldots,v_{i+1}]).
$$
Endow each cochain space with the positive definite inner product for which the elementary cochains are orthonormal, and let $\delta_i^*$ be the adjoint of $\delta_i$.
The combinatorial \emph{$i$-up Laplace operator}, \emph{$i$-down Laplace operator}, and \emph{$i$-th Laplace operator} on $C^i(K;\mathbb R)$ are defined respectively by
$$
L_i^{\mathrm{up}}(K)=\delta_i^*\delta_i,
\quad L_i^{\mathrm{down}}(K)=\delta_{i-1}\delta_{i-1}^*,
\quad L_i(K)=L_i^{\mathrm{up}}(K)+L_i^{\mathrm{down}}(K).
$$
By Eckmann's discrete Hodge theorem~\cite{E1944}, $\ker L_i(K) \cong \widetilde H_i(K;\mathbb R)$.

To define the signless operators, let $D_i(K;\mathbb R)$ be the real vector space with basis the unoriented faces in $S_i(K)$, with $D_{-1}(K;\mathbb R)=\mathbb R$. For $i\ge0$, the \emph{signless boundary map} $|\partial_i|:D_i(K;\mathbb R)\to D_{i-1}(K;\mathbb R)$ is given by
$$
|\partial_i|\{v_0,\ldots,v_i\}
=\sum_{j=0}^i\{v_0,\ldots,\widehat v_j,\ldots,v_i\}.
$$
Let $D^i(K;\mathbb R)$ be the dual space of $D_i(K;\mathbb R)$, with dual basis $\{\sigma^*:\sigma\in S_i(K)\}$. The \emph{signless coboundary map}
$|\delta_i|:D^i(K;\mathbb R)\to D^{i+1}(K;\mathbb R)$ is defined by
$|\delta_i|f=f\circ|\partial_{i+1}|$ for $f\in D^i(K;\R)$.

Endow each $D^i(K;\R)$ with the inner product making the dual basis orthonormal, and let $|\delta_i^*|$ be the adjoint of $|\delta_i|$, so that
$$
\langle |\delta_i|f,g\rangle =\langle f,|\delta_i^*| g\rangle.
$$
The \emph{$i$-up signless Laplace operator} and \emph{$i$-down signless Laplace operator} on $D^i(K;\mathbb R)$ are defined by
\begin{equation}\label{eq:signless-operators}
Q_i^{\mathrm{up}}(K)=|\delta_i^*||\delta_i|,
\quad
Q_i^{\mathrm{down}}(K)=|\delta_{i-1}||\delta_{i-1}^*|.
\end{equation}
Both operators are self-adjoint and positive semidefinite.
In general, the signless boundary maps do not form a chain complex; homology in this paper is always taken with respect to the signed maps $\partial_i$.

For each $f \in D^i(K;\R)$, a direct expansion (see also~\cite{FanShe}) gives
\begin{equation}\label{Q-up}
(Q_i^{\mathrm{up}}(K)f)(\sigma)=\deg_K(\sigma) f(\sigma) + \sum_{\sigma' \in S_i(K):\, \sigma' \cup \sigma \in S_{i+1}(K)} f(\sigma'),
\end{equation}
\begin{equation}\label{Q-dn}
(Q_i^{\mathrm{down}}(K)f)(\sigma)=|\sigma| f(\sigma) + \sum_{\sigma' \in S_i(K):\, \sigma' \cap \sigma \in S_{i-1}(K)} f(\sigma'),
\end{equation}
where the \emph{degree} $\deg_K(\sigma)$ of an $i$-face $\sigma$ is the number of $(i+1)$-faces of $K$ containing $\sigma$.
Since $Q_i^{\mathrm{up}}(K)$ and $Q_{i+1}^{\mathrm{down}}(K)$ share the same nonzero eigenvalues, it suffices to analyze $Q_{i+1}^{\mathrm{down}}(K)$.

Define the \emph{$i$-down adjacency operator} $A_{i}^{\mathrm{down}}(K)$ on $S_{i}(K)$ by
\[
A_{i}^{\mathrm{down}}(K)_{\sigma,\sigma'}=
\begin{cases}
0, & \text{if } \sigma =\sigma',\\
1, & \text{if } \sigma' \cap \sigma \in S_{i-1}(K),\\
0, & \text{otherwise}.
\end{cases}
\]
Hence
\[
Q_{i}^{\mathrm{down}}(K)=(i+1)I + A_{i}^{\mathrm{down}}(K).
\]
Let $\Gamma_{i}(K)$ denote the \emph{$i$-down graph} of $K$, whose vertex set is $S_{i}(K)$ and in which two $i$-faces are adjacent if they are $i$-down neighbors.
Then $A_{i}^{\mathrm{down}}(K)$ is the adjacency matrix of $\Gamma_{i}(K)$; it is irreducible if and only if $\Gamma_{i}(K)$ is connected, or equivalently, $K$ is $i$-down path connected.

When $\dim K=r\ge1$, we write $\q_{r-1}(K)$ for the spectral radius of
$Q_{r-1}^{\mathrm{up}}(K)$, called the \emph{signless Laplacian spectral radius} of $K$, which equals the spectral radius of $Q_{r}^{\mathrm{down}}(K)$.
By the matrix identity above,
\begin{equation}\label{eq:face-adjacency}
\q_{r-1}(K)=r+1+\rho(\Gamma_r(K)),
\end{equation}
where $\rho(\Gamma_r(K))$ denotes the spectral radius of $A_{r}^{\mathrm{down}}(K)$.

\subsection{Clique complexes and replacement sets}
Let $G$ be a graph.
Write $\deg_G(v)$ for the degree of a vertex $v$ in $G$, and $\Delta(G)$ for the maximum degree of $G$.
For $U\subseteq V(G)$, let $G[U]$ denote the subgraph induced by $U$, and set $G-U=G[V(G)\setminus U]$. For vertex-disjoint graphs $G$ and $H$, their \emph{join} $G\vee H$ is obtained from $G\cup H$ by adding all edges between $V(G)$ and $V(H)$.
Then
$$
\Cl(G\vee H)=\Cl(G)*\Cl(H).
$$

For the replacement-set arguments, write $X=\Cl(G)$ and $n=|V(G)|$.
Fix an $r$-face $\sigma=\{v_0,\ldots,v_r\}$.
For $0\le i\le r$, define the \emph{$i$-th replacement set of $\sigma$} by
\[
R_i(\sigma)=
\bigl\{u\in V(G)\setminus\sigma:
(\sigma\setminus\{v_i\})\cup\{u\}\in S_r(X)\bigr\}.
\]

\begin{lemma}\label{lem:replacement}
If $\omega(G)=r+1$, then the following hold for every $r$-face $\sigma$.
\begin{enumerate}
\item[\rm (1)] The sets $R_0(\sigma),\ldots, R_r(\sigma)$ are pairwise disjoint.
\item[\rm (2)] Every $\{v_i\}\cup R_i(\sigma)$ is an independent set of $G$ for $i=0,1,\ldots,r$.
\item[\rm (3)] The degree of $\sigma$ in $\Gamma_r(X)$ is $\sum_{i=0}^r|R_i(\sigma)|$.
\item[\rm (4)] $\sum_{i=0}^r|R_i(\sigma)|\le n-r-1$.
\end{enumerate}
\end{lemma}

\begin{proof}
(1) If a vertex $v$ lies in both $R_i(\sigma)$ and $R_j(\sigma)$ for $i\ne j$, then $v$ is adjacent to every vertex of $\sigma$, producing a $K_{r+2}$ in $G$. Thus the replacement sets are pairwise disjoint.

(2) If two vertices in $R_i(\sigma)$ were adjacent, then together with $\sigma\setminus\{v_i\}$ they would form a $K_{r+2}$; similarly, no vertex of $R_i(\sigma)$ can be adjacent to $v_i$, as it would otherwise form a $K_{r+2}$ with $\sigma$. Hence $\{v_i\}\cup R_i(\sigma)$ is independent.

(3) Every neighbor of $\sigma$ in $\Gamma_r(X)$ arises by replacing a unique vertex $v_i$ of $\sigma$, so $\deg_{\Gamma_r(X)}(\sigma)=\sum_{i=0}^r|R_i(\sigma)|$.

(4) Since $R_0(\sigma),\ldots,R_r(\sigma)$ are pairwise disjoint subsets of $V(G)\setminus\sigma$, their total size is at most $n-r-1$.
\end{proof}

\section{Spectral maximum, vertex deletion, and homotopy type}\label{sec:maximum-deletion}

In this section, we first establish the sharp upper bound on $\q_{r-1}(X)$ and characterize the equality cases, and then relate the spectral deficit $n-\q_{r-1}(X)$ to vertex deletion, homotopy type, and the $h$-vector.

\begin{samepage}
\begin{theorem}\label{thm:general-order}
Let $G$ be a graph of order $n$, and let $X=\Cl(G)$ with $\dim X=r\ge1$. Then
\begin{equation}\label{eq:general-order}
\q_{r-1}(X)\le n.
\end{equation}
Equality holds if and only if $G\cong K_{a_0,a_1,\ldots,a_r}$,
where each $a_i\ge1$ and $\sum_{i=0}^{r}a_i=n$.
\end{theorem}
\end{samepage}

\begin{proof}
Since $\omega(G)=r+1$, Lemma~\ref{lem:replacement} gives
$d_{\Gamma_r(X)}(\sigma)\le n-r-1$ for every $r$-face $\sigma$ of $X$.
By \eqref{eq:face-adjacency} and the maximum-degree bound for the adjacency spectral radius,
$$
\q_{r-1}(X)
 =r+1+\rho(\Gamma_r(X))
 \le r+1+\Delta(\Gamma_r(X))
 \le n.
$$

We now characterize the equality case.
Suppose that $\q_{r-1}(X)=n$. Then $\rho(\Gamma_r(X))=\Delta(\Gamma_r(X))=n-r-1$.
Choose an $r$-face $\sigma=\{v_0,\ldots,v_r\}$ of degree $n-r-1$ in $\Gamma_r(X)$, and set
$V_i=\{v_i\}\cup R_i(\sigma)$ for $0\le i\le r$.
By Lemma~\ref{lem:replacement} and the choice of $\sigma$, the sets $V_0,\ldots,V_r$ partition $V(G)$:
$$
 V(G)=V_0\cup V_1\cup\cdots\cup V_r,
 \quad
 V_i\cap V_j=\emptyset\quad(i\ne j),
$$
and each $V_i$ is an independent set of $G$.
Moreover, by the definition of replacement sets, $v_i$ is adjacent to every vertex of $V_j$ whenever $i\ne j$.

We first show that $\Gamma_r(X)$ is connected.
Let $\eta$ be an arbitrary $r$-face of $X$.
Because each $V_i$ is independent, $\eta$ contains at most one vertex from each $V_i$; since $|\eta|=r+1$, it contains exactly one from each part.
Write $\eta=\{u_0,\ldots,u_r\}$ with $u_i\in V_i$ for $0\le i\le r$.
Starting from $\eta$, replace $u_i$ with $v_i$ successively for $i=0,\ldots,r$, skipping steps where $u_i=v_i$.
Since $v_i$ is adjacent to every vertex of $V_j$ for $j\ne i$,
each resulting set is again an $r$-face of $X$, and consecutive faces share an $(r-1)$-face and are therefore adjacent in $\Gamma_r(X)$.
After all replacements, we arrive at $\sigma$.
Thus there is a path from $\eta$ to $\sigma$ in $\Gamma_r(X)$, so $\Gamma_r(X)$ is connected.

We next show that $\bigcup_{i=0}^{r}R_i(\eta)=V(G)\setminus\eta$ for every $r$-face $\eta$.
Since $\Gamma_r(X)$ is connected, $A_r^{\mathrm{down}}(X)$ is irreducible.
Note that $A_r^{\mathrm{down}}(X)$ is nonnegative, and each row sum equals the degree of the corresponding $r$-face in $\Gamma_r(X)$.
As the spectral radius of $A_r^{\mathrm{down}}(X)$ equals its maximum row sum $n-r-1$, the theory of irreducible nonnegative matrices implies that every row sum equals $n-r-1$.
Thus $d_{\Gamma_r(X)}(\eta)=n-r-1$ for every $\eta\in S_r(X)$, so $\Gamma_r(X)$ is $(n-r-1)$-regular.
By Lemma~\ref{lem:replacement},
$$\sum_{i=0}^{r}|R_i(\eta)|=d_{\Gamma_r(X)}(\eta)=n-r-1=|V(G)\setminus\eta|,$$
whence $\bigcup_{i=0}^{r}R_i(\eta)=V(G)\setminus\eta$.

Finally, we verify that $G\cong K_{|V_0|,\ldots,|V_r|}$, for which it suffices to show that all edges between distinct parts $V_i$ and $V_j$ are present.
Fix $i\ne j$.
All edges between $\{v_i\}$ and $V_j$, and between $V_i$ and $\{v_j\}$, follow directly from the definition of the replacement sets.
It remains to consider $u\in R_i(\sigma)$ and $v\in R_j(\sigma)$.
Set $\tau=(\sigma\setminus\{v_i\})\cup\{u\}$.
By the definition of $R_i(\sigma)$, $\tau$ is an $r$-face of $X$, and clearly $v\notin\tau$.
Since $\bigcup_{k=0}^{r} R_k(\tau)=V(G)\setminus\tau$, the vertex $v$ can replace some vertex of $\tau$.
Because $v$ and $v_j$ both lie in the independent set $V_j$, they are nonadjacent, so the vertex of $\tau$ replaced by $v$ must be $v_j$.
Hence $(\tau\setminus\{v_j\})\cup\{v\}$ is an $r$-face containing both $u$ and $v$, so $uv\in E(G)$.
Therefore $G\cong K_{|V_0|,\ldots,|V_r|}$.

Conversely, suppose that $G\cong K_{a_0,\ldots,a_r}$ with each $a_i\ge1$ and $\sum_{i=0}^{r}a_i=n$.
Every $r$-face $\sigma$ of $X$ contains exactly one vertex from each part, and the vertex in the $i$-th part can be replaced by any of the other $a_i-1$ vertices in that part. Hence
$$
 d_{\Gamma_r(X)}(\sigma)
 =\sum_{i=0}^{r}(a_i-1)
 =n-r-1
 \quad\text{for every }\sigma\in S_r(X).
$$
Thus $\Gamma_r(X)$ is $(n-r-1)$-regular, and \eqref{eq:face-adjacency} gives
$\q_{r-1}(X)=r+1+(n-r-1)=n$.
\end{proof}

\begin{remark}
Theorem~\ref{thm:general-order} does not assume that $X$ is pure; equality forces $G$ to be complete $(r+1)$-partite and hence forces $X$ to be pure.
\end{remark}

\begin{remark}\label{rem:multipartite-topology}
The homotopy type of the extremal complexes follows from their join decomposition:
$$
\Cl(K_{a_0,\ldots,a_r})=O_{a_0}*\cdots*O_{a_r}
\simeq\bigvee_{j=1}^{\prod_{i=0}^r(a_i-1)}S^r.
$$
Indeed, if some $a_i=1$, the join is a cone.
Otherwise, let $v_1,\ldots,v_a$ be the vertices of $O_a$
and write
\[
X=|K*O_a|=\bigcup_{i=1}^a C_i,
\qquad C_i=|\{v_i\}*K|.
\]
Then each $C_i$ is a cone on $|K|$, and
$C_i\cap C_j=|K|$ for $i\ne j$.
Since $C_1$ is contractible, Lemma~\ref{lem:quotient}
gives $X\simeq X/C_1$.
Collapsing $C_1$ to a point also collapses the common
base $|K|$ of the remaining cones to that point.
Thus each $C_i$ becomes $C_i/|K|\cong S|K|$ (the suspension of $|K|$)
for $i\ge 2$, and these suspensions meet only
at the identified point. Consequently,
\[
X\simeq X/C_1
\cong\bigvee_{i=2}^a C_i/|K|
\cong\bigvee_{i=2}^a S|K|.
\]
Starting with $|O_{a_0}|\cong\bigvee^{a_0-1}S^0$
and applying this observation inductively yields
the desired formula.
In particular, for every field $\mathbb F$,
\begin{equation}\label{eq:multipartite-betti}
\beta_r(\Cl(K_{a_0,\ldots,a_r});\mathbb F)
=\prod_{i=0}^r(a_i-1).
\end{equation}
\end{remark}

When the top-dimensional homology vanishes, Theorem~\ref{thm:general-order} specializes as follows.

\begin{corollary}\label{cor:hole-free}
Let $X=\Cl(G)$ have dimension $r\ge1$ and $n$ vertices, and suppose that $\beta_r(X;\mathbb R)=0$. Then $\q_{r-1}(X)\le n$, with equality if and only if $G\cong K_{a_0,\ldots,a_r}$ for positive integers $a_0,\ldots,a_r$ at least one of which is $1$.
\end{corollary}

\begin{proof}
By Theorem~\ref{thm:general-order}, $\q_{r-1}(X)=n$ if and only if
$G\cong K_{a_0,\ldots,a_r}$ for positive integers $a_0,\ldots,a_r$ summing to $n$.
By~\eqref{eq:multipartite-betti}, $\beta_r(X;\mathbb R)=0$ precisely when at least one part of this complete $(r+1)$-partite graph is a singleton.
\end{proof}

\begin{remark}
Fan, She, and Zhang~\cite[Corollary~1.8]{FanShe} proved that every
pure $r$-dimensional complex $X$ on $n$ vertices without $r$-holes (that is, $\beta_r(X;\R)=0$) satisfies
$\q_{r-1}(X) \le rn-r^2+1$, with equality precisely when the facets are
all $(r+1)$-subsets of an $n$-set containing a fixed vertex.
For flag complexes, Corollary~\ref{cor:hole-free} gives the smaller
bound $n$ whenever $r\ge2$ and $n>r+1$, along with the equality characterization above.
\end{remark}

We now show how the spectral deficit $n-\q_{r-1}(X)$ bounds the number of vertices that must be deleted from $X$ to obtain a pure, balanced, vertex-decomposable induced subcomplex.

\begin{theorem}\label{thm:vertex-deletion}
Let $G$ be an $n$-vertex graph with $\omega(G)=r+1$, where $r\ge1$,
and let $X=\Cl(G)$. There exists $W\subseteq V(G)$ such that
\[
|W|\le\left\lfloor n-\q_{r-1}(X)\right\rfloor
\]
and $Y=\Cl(G-W)$ is pure of dimension $r$, balanced, and
vertex-decomposable. In particular, $Y$ is Cohen-Macaulay over every
field. Moreover, $Y$ is homotopy equivalent to a wedge of $r$-spheres.
\end{theorem}

\begin{proof}
Choose an $r$-face $\sigma=\{v_0,\ldots,v_r\}$ of maximum degree in $\Gamma_r(X)$.
Let $R=\bigcup_{i=0}^{r} R_i(\sigma)$, and set $W=V(G)\setminus(\sigma\cup R)$ and $Y=\Cl(G-W)$.
By Lemma~\ref{lem:replacement}, the replacement sets are pairwise disjoint subsets of $V(G)\setminus\sigma$, so
$$
|W|=n-r-1-\sum_{i=0}^{r}|R_i(\sigma)|=n-r-1-d_{\Gamma_r(X)}(\sigma).
$$
Since $\sigma$ has maximum degree in $\Gamma_r(X)$, \eqref{eq:face-adjacency} gives
$$
\q_{r-1}(X)=r+1+\rho(\Gamma_r(X))\le r+1+d_{\Gamma_r(X)}(\sigma).
$$
Hence $|W|\le n-\q_{r-1}(X)$, and since $|W|$ is an integer, $|W|\le\lfloor n-\q_{r-1}(X)\rfloor$.

We now verify that $Y$ has the claimed combinatorial and topological properties.
For $i=0,\ldots,r$, assign color $i$ to every vertex of $V_i:=\{v_i\}\cup R_i(\sigma)$.
By Lemma~\ref{lem:replacement}, each $V_i$ is independent in $G$,
so every face of $Y$ contains at most one vertex from $V_i$.
Therefore $Y$ is balanced.

Next, let $\tau$ be an arbitrary maximal face of $Y$.
Since $Y$ is a subcomplex of $X$ and each $V_i$ is independent in $G$,
$\tau$ contains at most one vertex from each of $V_0,\ldots,V_r$.
If $\tau\cap V_i=\emptyset$ for some $i$, then $\tau\cup\{v_i\}$ is a face of $Y$ because $v_i$ is adjacent to every vertex of $V_j$ whenever $j\ne i$, contradicting the maximality of $\tau$.
Thus $\tau$ contains exactly one vertex from each $V_i$, so $\dim\tau=r$.
Hence $Y$ is pure of dimension $r$.

To see that $Y$ is vertex-decomposable, note first that if $R=\emptyset$, then $Y=\sigma$ is a simplex and therefore vertex-decomposable.
Suppose $R\ne\emptyset$ and let $\pi=\{R_0(\sigma),\ldots,R_r(\sigma)\}$.
In the complement $\overline{G[R]}$, each $R_i(\sigma)$ is a clique and $\bigcup_{i=0}^{r} R_i(\sigma)=R$, so $\pi$ is a clique vertex-partition of $\overline{G[R]}$.
Since $G-W=G[\sigma\cup R]$, we have $\overline{G-W}=(\overline{G[R]})^\pi$, and therefore
$$
Y=\Cl(G-W)=\operatorname{Ind}(\overline{G-W})=\operatorname{Ind}((\overline{G[R]})^\pi).
$$
By Lemma~\ref{lem:cook-nagel}, $Y$ is vertex-decomposable.
Because $Y$ is also pure, it is Cohen-Macaulay over every field.

It remains to show that $Y$ is homotopy equivalent to a wedge of $r$-spheres.
Consider the subcomplex
$$
A=\bigcup_{i=0}^{r}\operatorname{st}_Y(v_i)=\bigcup_{v \in \sigma}\operatorname{st}_Y(v).
$$
Since $Y$ is a flag complex and $\sigma$ is a face of $Y$, Lemma~\ref{lem:star-union} implies that $A$ is contractible; moreover, $A$ is nonempty because $\sigma\in A$.
By Lemma~\ref{lem:quotient}, the quotient map $|Y|\to |Y|/|A|$ is a homotopy equivalence, so it suffices to identify $|Y|/|A|$.

Every face of $Y$ containing some $v_i$ lies in $\operatorname{st}_Y(v_i)\subseteq A$.
Recall that every face of $Y$ contains at most one vertex from each $V_i$.
If a face $\tau\in Y$ meets $V_i$ in the empty set for some $i$, then $\tau$ has at most $r$ vertices, all adjacent to $v_i$ by the definition of replacement sets; thus $\tau\cup\{v_i\}\in Y$, so $\tau\in\operatorname{st}_Y(v_i)\subseteq A$.
Consequently, every face of $Y$ outside $A$ contains exactly one vertex from each $R_i(\sigma)$, meaning that the faces of $Y$ outside $A$ are precisely the $r$-faces corresponding to cliques of order $r+1$ in $G[R]$.
Let $b$ be the number of these cliques.

Because every proper face of such an $r$-face misses some $V_i$, its entire boundary lies in $A$.
Thus $|Y|$ is obtained from $|A|$ by attaching $b$ closed $r$-simplices along their boundaries.
The quotient map $|Y|\to|Y|/|A|$ collapses $|A|$ to a single point and restricts to a homeomorphism from $|Y|\setminus|A|$ onto the complement of that point in $|Y|/|A|$.
Since the quotient of a closed $r$-simplex by its boundary is homeomorphic to $S^r$, and since any two distinct such $r$-faces intersect inside $A$, their images in $|Y|/|A|$ are $b$ copies of $S^r$ meeting only at the collapsed point of $|A|$.
Therefore,
$$
|Y|/|A|\cong\bigvee_{j=1}^{b}S^r
$$
(when $b=0$, we have $Y=A$, and both sides are a single point).
Combining this with $|Y|\simeq |Y|/|A|$ we completes the proof.
\end{proof}

\begin{remark}\label{rem:deletion-construction}
In Theorem~\ref{thm:vertex-deletion}, one may choose an $r$-face
$\sigma$ of maximum degree in $\Gamma_r(X)$ and take
\[
R=\bigcup_{i=0}^{r} R_i(\sigma),\quad
W=V(G)\setminus(\sigma\cup R).
\]
The number of sphere summands is then the number of cliques of
order $r+1$ in $G[R]$, which equals $\beta_r(\Cl(G-W);\mathbb F)$ for every field $\mathbb F$ by the homology of a wedge of $r$-spheres.
\end{remark}

The same construction determines the entire $h$-vector of $Y$.
Although the following identity is an instance of~\cite[Proposition~3.8]{CookNagel}, we include a short direct counting proof.

\begin{corollary}\label{cor:deletion-h-vector}
Let $\sigma$, $R$, $W$, and $Y=\Cl(G-W)$ be as in the proof of
Theorem~\ref{thm:vertex-deletion}, and put $K_0=\Cl(G[R])$.
Then
\begin{equation}\label{eq:deletion-h-vector}
h_Y(t)=\sum_{\tau\in K_0}t^{|\tau|},
\quad
h_j(Y)=f_{j-1}(K_0)\quad(0\le j\le r+1).
\end{equation}
In particular, for every field $\mathbb F$,
\[
h_{r+1}(Y)=f_r(K_0)=\beta_r(Y;\mathbb F).
\]
\end{corollary}

\begin{proof}
Recall that $R=\bigcup_{i=0}^r R_i(\sigma)$ and that each $V_i=\{v_i\}\cup R_i(\sigma)$ ($0\le i\le r$) is independent in $G$.
Fix $\tau\in K_0$. Since each $R_i(\sigma)$ is independent, $\tau$ meets exactly $|\tau|$ of the parts $V_0,\ldots,V_r$.
A face $\eta\in Y$ satisfies $\eta\cap R=\tau$ if and only if $\eta$ is obtained from $\tau$ by adjoining an arbitrary subset of the vertices $v_i$ from the remaining $r+1-|\tau|$ parts; indeed, those $v_i$ are adjacent to every vertex of $\tau$ and to one another, whereas no $v_i$ from a part already met by $\tau$ can be adjoined. Consequently,
\[
\sum_{\eta\in Y}x^{|\eta|}
=\sum_{\tau\in K_0}x^{|\tau|}(1+x)^{r+1-|\tau|}.
\]
Substituting $x=t/(1-t)$ and multiplying by $(1-t)^{r+1}$ yields
$$
h_Y(t)=\sum_{\eta \in Y} t^{|\eta|} (1-t)^{r+1-|\eta|} =\sum_{\tau \in K_0} t^{|\tau|}=\sum_{j=0}^{r+1} f_{j-1}(K_0)t^j.
$$
Comparing coefficients with~\eqref{eq:h-polynomial} gives~\eqref{eq:deletion-h-vector}, and the final equality follows from Remark~\ref{rem:deletion-construction}.
\end{proof}

In particular, when $W=\emptyset$ (so $Y=X$), the complex $X$ itself satisfies $h_j(X)=f_{j-1}(K_0)$ for $0\le j\le r+1$, where $K_0=\Cl(G[R])$ is formed from the replacement sets of a maximum-degree $r$-face.

\begin{corollary}\label{cor:near-maximum-topology}
Let $G$ be an $n$-vertex graph with $\omega(G)=r+1$, where $r\ge1$,
and let $X=\Cl(G)$. If $\q_{r-1}(X)>n-1$, then $X$ is pure of
dimension $r$, balanced, vertex-decomposable, and Cohen-Macaulay over
every field. Moreover,
\[
X\simeq\bigvee_{j=1}^{\beta_r(X;\mathbb R)}S^r.
\]
\end{corollary}

\begin{proof}
By Theorem~\ref{thm:general-order}, $0\le n-\q_{r-1}(X)<1$, so $W=\emptyset$ in Theorem~\ref{thm:vertex-deletion}. This yields all assertions, with the number of sphere summands determined by reduced homology.
\end{proof}

\begin{corollary}\label{cor:homology-obstruction}
Let $X$ be an $n$-vertex flag complex of dimension $r\ge1$.
If $\widetilde H_k(X;\mathbb F)\ne0$ for some field $\mathbb F$
and some $0\le k<r$, then $\q_{r-1}(X)\le n-1$.
\end{corollary}

\begin{proof}
Since a wedge of $r$-spheres has no reduced homology below dimension $r$, the assertion follows by contraposition from Corollary~\ref{cor:near-maximum-topology}.
\end{proof}

\begin{remark}\label{rem:near-maximum-consequences}
Under the hypotheses of Corollary~\ref{cor:near-maximum-topology},
the reduced integer homology groups satisfy
\[
\widetilde H_i(X;\mathbb Z)=0\quad(0\le i<r),\quad
\widetilde H_r(X;\mathbb Z)\cong\mathbb Z^{\beta_r(X;\mathbb R)},
\]
so the top Betti number does not depend on the coefficient field.
In particular, $X$ is contractible if and only if
$\beta_r(X;\mathbb R)=0$, and $X\simeq S^r$ when
$\beta_r(X;\mathbb R)=1$.
\end{remark}

The deletion bound in Theorem~\ref{thm:vertex-deletion} is sharp in general. For $k\ge0$ and $n-k\ge r+1$, let $G$ consist of a complete $(r+1)$-partite graph on $n-k$ vertices together with $k$ isolated vertices. Because the isolated vertices lie in no $r$-face, applying Theorem~\ref{thm:general-order} to the multipartite component gives $\q_{r-1}(X)=n-k$. Any pure $r$-dimensional induced subcomplex must delete all $k$ isolated vertices, so at least $k=n-\q_{r-1}(X)$ deletions are necessary. Taking $k=1$ produces a disconnected complex with $\q_{r-1}(X)=n-1$, showing that the strict inequality in Corollary~\ref{cor:near-maximum-topology} cannot be weakened to $\q_{r-1}(X)\ge n-1$ without extra assumptions such as purity or connectedness.

\section{The endpoint for pure flag complexes}\label{sec:endpoint}

When $X$ is pure, the conclusions of Corollary~\ref{cor:near-maximum-topology} (aside from balancedness) extend to $\q_{r-1}(X)=n-1$. We begin by classifying the regular case that appears at this threshold.

\begin{lemma}\label{lem:one-exception}
Let $G$ be an $n$-vertex graph whose clique complex $X$ is pure of
dimension $r\ge1$. If
\[
d_{\Gamma_r(X)}(\sigma)=n-r-2
\]
for every $\sigma\in S_r(X)$, then
\[
G\cong C_5\vee K_{a_1,\ldots,a_{r-1}}
\]
for positive integers $a_1,\ldots,a_{r-1}$ (when $r=1$, the multipartite factor is absent and $G\cong C_5$).
\end{lemma}

\begin{proof}
Write $\Gamma=\Gamma_r(X)$. By Lemma~\ref{lem:replacement},
every $r$-face $\sigma$ of $X$ leaves exactly one vertex outside $\sigma$ and all its
replacement sets; call this vertex the \emph{exceptional vertex} for $\sigma$.
Fix $\sigma=\{v_0,\ldots,v_r\}$, set $R_i=R_i(\sigma)$ and $V_i=\{v_i\}\cup R_i$, and denote
its exceptional vertex by $w$. Thus
\[
V(G)=\{w\}\mathbin{\dot\cup}V_0\mathbin{\dot\cup}\cdots
\mathbin{\dot\cup}V_r,
\]
where each $V_i$ is independent in $G$, and $v_i$ is adjacent to every vertex of $V_j$ for $j\ne i$.

Let $I=\{i:wv_i\notin E(G)\}$. We have $|I|\ge2$: $I=\emptyset$ would yield a clique of order $r+2$, while $I=\{i\}$ would put $w$ in $R_i$.
By purity, some $r$-face $\eta$ of $X$ contains $w$.
The remaining $r$ vertices of $\eta$ occupy $r$ distinct sets among $V_0,\ldots,V_r$.
For each occupied index $i\in I$, the vertex $v_i$ lies outside
$\eta$ and is nonadjacent to both $w$ and the vertex in $\eta\cap V_i$, so $v_i$ is exceptional for $\eta$.
If $|I|\ge3$, there are at least $|I|-1\ge2$ occupied indices in $I$, giving at least two exceptional vertices for $\eta$, a contradiction.
Relabeling the indices if necessary, we may therefore assume $I=\{0,1\}$.

For $a\in R_i$, let
\[
m(a)=\sum_{j\ne i}|\{b\in R_j:ab\notin E(G)\}|.
\]
We compare the degrees of $\sigma$ and $\tau=(\sigma\setminus\{v_i\})\cup\{a\}$ in $\Gamma$.
The replacement vertices of $\tau$ are accounted for as follows.
The vertices of $(R_i\setminus\{a\})\cup\{v_i\}$ provide $|R_i|$ replacements of $a$. For $j\ne i$, a vertex of $R_j$ replaces $v_j$ precisely when it is adjacent to $a$, so the total loss across these sets is $m(a)$. Finally, $w$ is a replacement vertex for $\tau$ precisely when $i\in\{0,1\}$ and $aw\in E(G)$.
Since $d_\Gamma(\tau)=d_\Gamma(\sigma)=\sum_j|R_j|$, we obtain
\begin{equation}\label{eq:one-exception-missing}
m(a)=
\begin{cases}
1,& \text{if } i\in\{0,1\}\text{ and }aw\in E(G),\\
0,&\text{otherwise}.
\end{cases}
\end{equation}

Set $A_i=N_G(w)\cap R_i$ for $i=0,1$.
By~\eqref{eq:one-exception-missing}, every missing edge between distinct sets $R_i$ has one endpoint in $A_0$ and the other in $A_1$, and every vertex in $A_0\cup A_1$ is incident with exactly one such missing edge.
Purity of $X$ implies $A_0\cup A_1\ne\emptyset$; otherwise any clique containing $w$ could use only the $r-1$ independent sets $V_2,\ldots,V_r$ and would have size at most $r$.
Hence both $A_0$ and $A_1$ are nonempty.
For any $b_0 \in A_0$ and $b_1 \in A_1$, the edge $b_0b_1$ must be absent, since otherwise $\{w,b_0,b_1,v_2,\ldots,v_r\}$ would form a clique of order $r+2$. Equation~\eqref{eq:one-exception-missing} then forces $A_0=\{b_0\}$ and $A_1=\{b_1\}$, with $b_0b_1$ as the unique missing edge between distinct replacement sets among $V_0,\ldots,V_r$.

Now consider the $r$-face $\eta=\{w,b_0,v_2,\ldots,v_r\}$.
The replacements of $w$ are precisely $\{v_1\}\cup(R_1\setminus\{b_1\})$, the only replacement of $b_0$ is $b_1$, and the replacements of $v_t$ for $t\ge2$ are precisely $N_G(w)\cap R_t$.
Therefore
\[
\sum_{i=0}^r|R_i|=d_\Gamma(\eta)
=|R_1|+1+\sum_{t=2}^r|N_G(w)\cap R_t|,
\]
or equivalently,
\[
1=|R_0|+\sum_{t=2}^r|R_t\setminus N_G(w)|.
\]
Since $b_0\in R_0$, this forces $R_0=\{b_0\}$ and $R_t\subseteq N_G(w)$ for all $t\ge2$. By symmetry, $R_1=\{b_1\}$. The vertices $v_0,v_1,b_0,w,b_1$, in that cyclic order, induce a $5$-cycle that is completely joined to each of the independent sets $V_2,\ldots,V_r$, and all edges between distinct sets $V_2,\ldots,V_r$ are present. This proves the assertion.
\end{proof}

\begin{theorem}\label{thm:pure-endpoint}
Let $X$ be an $n$-vertex pure flag complex of dimension $r\ge1$.
If $\q_{r-1}(X)\ge n-1$, then $X$ is Cohen-Macaulay over every
field and
\[
X\simeq\bigvee_{j=1}^{\beta_r(X;\mathbb R)}S^r.
\]
\end{theorem}

\begin{proof}
Write $X=\Cl(G)$ and $\Gamma=\Gamma_r(X)$.
Apply the construction in Theorem~\ref{thm:vertex-deletion} to an
$r$-face $\sigma$ of maximum degree in $\Gamma$, obtaining
$Y=X-W$ with $|W|\le1$. The graph $\Gamma_r(Y)$ is connected:
every $r$-face of $Y$ contains one vertex from each $V_i$, and its
vertices can be replaced successively by $v_i$ to reach $\sigma$.
If $W=\{w\}$, then any $r$-face $F$ containing $w$ is adjacent
in $\Gamma$ to an $r$-face of $Y$, because $F\setminus\{w\}$
is an $(r-1)$-face of the pure $r$-dimensional complex $Y$.
Thus $\Gamma$ is connected.

If $\Delta(\Gamma)=n-r-1$, then $W=\emptyset$ and Theorem~\ref{thm:vertex-deletion} yields the result. Otherwise, \eqref{eq:face-adjacency} and Lemma~\ref{lem:replacement} give
\[
n-r-2\le\rho(\Gamma)\le\Delta(\Gamma)\le n-r-2.
\]
Since $\Gamma$ is connected, equality in the maximum-degree bound forces $\Gamma$ to be $(n-r-2)$-regular. Lemma~\ref{lem:one-exception} therefore gives
\[
X=\Cl(C_5)*O_{a_1}*\cdots*O_{a_{r-1}}.
\]
Here $\Cl(C_5)$ triangulates $S^1$, so the join argument in Remark~\ref{rem:multipartite-topology} yields
\[
X\simeq\bigvee_{j=1}^{\prod_{i=1}^{r-1}(a_i-1)}S^r,
\]
where the empty product is understood to be $1$, corresponding to the case $r=1$ in which $X=\Cl(C_5)\cong S^1$. 
If some $a_i=1$, then the join is a cone and hence contractible.
For Cohen-Macaulayness, the link of any face in this join is the join of its links in the factors. A link in $\Cl(C_5)$ is $\Cl(C_5)$, $O_2$, or $\{\emptyset\}$, while a link in $O_{a_i}$ is $O_{a_i}$ or $\{\emptyset\}$. Applying the same join argument to these links shows that their reduced homology vanishes below their dimension over every field, verifying~\eqref{eq:CM-criterion}.
\end{proof}

\begin{corollary}\label{cor:pure-homology-obstruction}
Let $X$ be an $n$-vertex pure flag complex of dimension $r\ge1$.
If $\widetilde H_k(X;\mathbb F)\ne0$ for some field $\mathbb F$
and some $0\le k<r$, then $\q_{r-1}(X)<n-1$.
\end{corollary}

\begin{proof}
This follows by contraposition from Theorem~\ref{thm:pure-endpoint}.
\end{proof}

\begin{remark}\label{rem:endpoint-distinction}
Note that Theorem~\ref{thm:pure-endpoint} requires no connectivity assumption on $\Gamma_r(X)$; its connectedness comes out of the deletion construction in the proof. As in Remark~\ref{rem:near-maximum-consequences}, the homotopy conclusion implies $\widetilde H_i(X;\mathbb Z)=0$ for $0\le i<r$ and $\widetilde H_r(X;\mathbb Z)\cong\mathbb Z^{\beta_r(X;\mathbb R)}$. Balancedness, however, fails at the endpoint $\q_{r-1}(X)=n-1$: for instance, $\Cl(C_5)$ is pure of dimension $1$ with $\q_0(\Cl(C_5))=4=5-1$ yet is not balanced, and more generally the complexes in Lemma~\ref{lem:one-exception} have spectral radius $n-1$ while their $1$-skeletons require $r+2$ colors. 
Likewise, since $|W|=1$ for the endpoint family in Lemma~\ref{lem:one-exception}, the $h$-vector formula in Corollary~\ref{cor:deletion-h-vector} applies only to the retained complex $Y=X-W$.
\end{remark}

\section{Link homology and Cohen-Macaulayness}\label{sec:links}

In this section, we bound the lower-dimensional homology of $X$ by restoring the vertices deleted in Theorem~\ref{thm:vertex-deletion} one at a time. Note that the links below are taken in the intermediate induced subcomplexes rather than in $X$ itself.

\begin{theorem}\label{thm:link-control}
Let $X=\Cl(G)$ have dimension $r\ge2$ and $n$ vertices, and let
$\mathbb F$ be a field. There exists a set
$W=\{w_1,\ldots,w_m\}$ with
\[
m\le\left\lfloor n-\q_{r-1}(X)\right\rfloor
\]
such that, for any ordering of $W$, the complexes
\[
X_0=X-W,\quad
X_j=X[V(X_0)\cup\{w_1,\ldots,w_j\}],\quad
L_j=\operatorname{lk}_{X_j}(w_j)
\]
satisfy
\begin{equation}\label{eq:link-betti-bound}
\beta_k(X;\mathbb F)
\le\sum_{j=1}^{m}\beta_{k-1}(L_j;\mathbb F)
\qquad(1\le k<r),
\end{equation}
where an empty sum is zero. More precisely, whenever $L_j$ has at least one vertex, there is an exact sequence
\begin{equation}\label{eq:attachment-sequence}
\widetilde H_k(L_j;\mathbb F)
\longrightarrow\widetilde H_k(X_{j-1};\mathbb F)
\longrightarrow\widetilde H_k(X_j;\mathbb F)
\longrightarrow\widetilde H_{k-1}(L_j;\mathbb F)
\longrightarrow\widetilde H_{k-1}(X_{j-1};\mathbb F).
\end{equation}
\end{theorem}

\begin{proof}
Choose $W$ as in Theorem~\ref{thm:vertex-deletion}, so that $X_0$ is
homotopy equivalent to a wedge of $r$-spheres. For each $j\ge1$,
\[
X_j=X_{j-1}\cup\bigl(\{w_j\}*L_j\bigr),\quad
X_{j-1}\cap\bigl(\{w_j\}*L_j\bigr)=L_j.
\]
The cone $\{w_j\}*L_j$ is contractible. Whenever $L_j$ has a vertex, Lemma~\ref{lemma:MV-seq} gives the exact sequence~\eqref{eq:attachment-sequence}, from which
\[
\beta_k(X_j;\mathbb F)
\le\beta_k(X_{j-1};\mathbb F)
+\beta_{k-1}(L_j;\mathbb F)
\quad(k\ge1).
\]
If $L_j$ has no vertices, then $X_j$ is obtained from $X_{j-1}$ by adding an isolated vertex $w_j$, so its positive-dimensional homology is unchanged and the same inequality holds. Iterating over $j=1,\ldots,m$ and using $\widetilde H_k(X_0;\mathbb F)=0$ for $1\le k<r$ proves~\eqref{eq:link-betti-bound}.
\end{proof}

\begin{corollary}\label{cor:one-vertex-link}
Let $X=\Cl(G)$ have dimension $r\ge2$ and $n$ vertices. If
$\q_{r-1}(X)>n-2$, then either $X$ is homotopy equivalent to a wedge
of $r$-spheres, or there is a vertex $w$ such that
\begin{equation}\label{eq:one-vertex-link}
\widetilde H_k(X;R)
\cong\widetilde H_{k-1}(\operatorname{lk}_X(w);R)
\qquad(1\le k<r),
\end{equation}
where $R=\mathbb Z$ or any field. In the second alternative,
$X-w$ is pure of dimension $r$, balanced, vertex-decomposable,
Cohen-Macaulay over every field, and homotopy equivalent to a wedge
of $r$-spheres.
\end{corollary}

\begin{proof}
The set $W$ in Theorem~\ref{thm:vertex-deletion} has at most one vertex.
If $W=\emptyset$, the first alternative holds. Otherwise write $W=\{w\}$. Since both $\widetilde H_k(X-w;R)$ and $\widetilde H_{k-1}(X-w;R)$ vanish for $1\le k<r$, the Mayer-Vietoris sequence gives~\eqref{eq:one-vertex-link} whenever $\operatorname{lk}_X(w)$ has a vertex; if $\operatorname{lk}_X(w)$ is empty, $w$ is isolated and both sides of~\eqref{eq:one-vertex-link} vanish. The remaining properties follow from the choice of $W$.
\end{proof}

This link control also yields a local-to-global Cohen-Macaulay criterion, as the $s$-Cohen-Macaulay property of the vertex links persists in the intermediate attaching links of Theorem~\ref{thm:link-control}.

\begin{theorem}\label{thm:local-global-CM}
Let $X=\Cl(G)$ be a pure $r$-dimensional complex on $n$ vertices,
where $r\ge2$, and fix a field $\mathbb F$ and an integer $s\ge1$.
Suppose that $\operatorname{lk}_X(v)$ is $s$-Cohen-Macaulay over
$\mathbb F$ for every vertex $v$. If
\[
\q_{r-1}(X)>n-s-1,
\]
then $X$ is Cohen-Macaulay over $\mathbb F$.
\end{theorem}

\begin{proof}
Take $W$, $X_j$, and $L_j$ as in Theorem~\ref{thm:link-control}.
The spectral assumption gives $|W|=m\le s$. For $1\le j\le m$, set
\[
D_j=\{w_{j+1},\ldots,w_m\}\cap
V(\operatorname{lk}_X(w_j)).
\]
Since $X_j$ is induced in $X$, we have
\[
L_j=\operatorname{lk}_{X_j}(w_j)=\operatorname{lk}_X(w_j)-D_j,
\qquad |D_j|\le m-j\le s-1.
\]
By the hypothesis on $\operatorname{lk}_X(w_j)$, the link $L_j$ is Cohen-Macaulay over $\mathbb F$ of dimension $r-1$, so $\widetilde H_i(L_j;\mathbb F)=0$ for $i<r-1$.
Theorem~\ref{thm:link-control} therefore gives $\widetilde H_k(X;\mathbb F)=0$ for $1\le k<r$.
Moreover, $X_0$ is connected, and each cone $\{w_j\}*L_j$ is attached to $X_{j-1}$ along a nonempty link $L_j$ for $j=1,\ldots,m$, so $X$ is connected and $\widetilde H_0(X;\mathbb F)=0$.

It remains to verify~\eqref{eq:CM-criterion} for nonempty faces.
Let $\eta\in X$ be nonempty and pick $v\in\eta$. Then
\[
\operatorname{lk}_X(\eta)
=\operatorname{lk}_{\operatorname{lk}_X(v)}
  (\eta\setminus\{v\}).
\]
Since $\operatorname{lk}_X(v)$ has dimension $r-1$, the link $\operatorname{lk}_{\operatorname{lk}_X(v)}(\eta\setminus\{v\})$ has dimension $r-|\eta|$, and Cohen-Macaulayness of $\operatorname{lk}_X(v)$ implies that its reduced homology vanishes below dimension $r-|\eta|$.
Combined with purity of $X$ and the global homology vanishing established above, this verifies~\eqref{eq:CM-criterion} for all faces of $X$.
\end{proof}

\begin{corollary}\label{cor:local-CM}
Let $X=\Cl(G)$ be pure of dimension $r\ge2$ on $n$ vertices.
If every vertex link is Cohen-Macaulay over a field $\mathbb F$
and $\q_{r-1}(X)>n-2$, then $X$ is Cohen-Macaulay over $\mathbb F$.
\end{corollary}

\begin{proof}
Apply Theorem~\ref{thm:local-global-CM} with $s=1$.
\end{proof}

\section{Sharpness and homological extremal problems}\label{sec:sharpness}

While the isolated-vertex example at the end of Section~\ref{sec:maximum-deletion} shows why $\q_{r-1}(X)>n-1$ is necessary in general, Theorem~\ref{thm:pure-endpoint} covers the endpoint $\q_{r-1}(X)=n-1$ for pure complexes. We now construct pure, $r$-down path connected, $r$-dimensional flag complexes with nonzero $(r-1)$-st homology whose spectral radii approach $n-1$ from below.
Note that the Cartesian product $G \square H$ of two graphs $G$ and $H$ is the graph with vertex set $V(G) \times V(H)$, where $(u_1,v_1)$ is adjacent to $(u_2,v_2)$ in $G \square H$ if and only if $u_1=u_2$ and $v_1$ is adjacent to $v_2$ in $H$, or $v_1=v_2$ and $u_1$ is adjacent to $u_2$ in $G$.

\begin{lemma}\label{lem:discrete-join}
Let $K$ be a complex of dimension $r\ge1$, and let $O_a$ be a zero-dimensional complex
on $a\ge1$ vertices. Then
\begin{equation}\label{eq:discrete-join}
\Gamma_{r+1}(K*O_a)\cong\Gamma_r(K)\mathbin{\square}K_a,
\quad
\q_r(K*O_a)=\q_{r-1}(K)+a.
\end{equation}
Moreover, $K * O_a$ is pure and $(r+1)$-down path connected whenever $K$ is pure and $r$-down path connected.
\end{lemma}

\begin{proof}
The $(r+1)$-faces of $K*O_a$ are precisely the sets
$\sigma\cup\{c\}$ with $\sigma\in S_r(K)$ and $c\in V(O_a)$.
Two such faces are down neighbors if and only if they share the same $c$ and have down-neighboring $r$-faces in $K$, or share the same $r$-face of $K$ and have distinct vertices of $O_a$. This gives the graph isomorphism in~\eqref{eq:discrete-join}. Equivalently,
\[
Q_{r+1}^{\mathrm{down}}(K*O_a)
=Q_r^{\mathrm{down}}(K)\otimes I_a
+I_{|S_r(K)|}\otimes J_a,
\]
where $J_a$ is the all-ones square matrix of order $a$.
Taking spectral radii gives the second identity in~\eqref{eq:discrete-join}.

The purity assertion follows directly from the description of the facets, and the connectedness assertion follows from the graph isomorphism because the Cartesian product of two connected graphs is connected.
\end{proof}

\begin{theorem}\label{thm:pure-sharpness}
For every $r\ge2$ and $n\ge2r+4$, there exists an $n$-vertex graph
$G$ whose clique complex $X$ is pure of dimension $r$ such that
$\Gamma_r(X)$ is connected,
\[
\widetilde H_{r-1}(X;\mathbb Z)\cong\mathbb Z,
\]
and
\begin{equation}\label{eq:pure-sharpness}
n-1-\frac{4}{\left\lfloor(n-2r+2)/2\right\rfloor}
< \q_{r-1}(X)<n-1.
\end{equation}
Consequently, for any fixed $r\ge2$ and $\varepsilon>0$, the
condition $\q_{r-1}(X)>n-1-\varepsilon$ does not imply the vanishing
of $\widetilde H_{r-1}(X;\mathbb R)$, even under purity and
connectedness of $\Gamma_r(X)$.
\end{theorem}

\begin{proof}
We first construct a two-dimensional example. Let $m\ge3$ and $a\ge1$.
Take disjoint sets
\[
A=\{a_1,\ldots,a_m\},\quad
B=\{b_1,\ldots,b_m\},\quad
C=\{c_1,\ldots,c_a\},
\]
and let $H_m$ be the bipartite graph with parts $A,B$ obtained from
$K_{m,m}$ by deleting the edges $a_1b_2$ and $a_2b_1$. Form
$H_m\vee O_a$ (with $C=V(O_a)$), and add
a vertex $w$ adjacent precisely to $a_1,a_2,b_1,b_2$. Denote the resulting
graph by $G_{m,a}$ and put
\[
Z=\Cl(G_{m,a}),\qquad
Y=Z-w=\Cl(H_m)*O_a,
\qquad N=2m+a+1.
\]

Since $H_m$ is connected and has no isolated vertices, $Y$
is pure of dimension two. The only triangles containing $w$ are
$\{w,a_1,b_1\}$ and $\{w,a_2,b_2\}$, every edge incident with
$w$ lies in one of these two triangles, and $G_{m,a}$ contains no $K_4$.
Thus $Z$ is pure of dimension two, and
$\operatorname{lk}_Z(w)$ is the disjoint union of the two edges
$a_1b_1$ and $a_2b_2$.

The complex $Y$ is a union of $a$ cones over the connected complex
$\Cl(H_m)$, one for each vertex of $C$. Repeated Mayer-Vietoris sequences, starting from a single cone, give
\[
\widetilde H_0(Y;\mathbb Z)=\widetilde H_1(Y;\mathbb Z)=0.
\]
Applying Mayer-Vietoris to $Z=Y\cup\operatorname{st}_Z(w)$ then yields
\begin{equation}\label{eq:sharpness-homology}
\widetilde H_1(Z;\mathbb Z)
\cong\widetilde H_0(\operatorname{lk}_Z(w);\mathbb Z)
\cong\mathbb Z.
\end{equation}
The graph $\Gamma_1(\Cl(H_m))$ is the line graph of the connected
graph $H_m$, so it is connected. By Lemma~\ref{lem:discrete-join},
$\Gamma_2(Y)$ is connected. Each triangle $\{w,a_i,b_i\}$ of $Z$ not in $Y$ shares its edge $a_ib_i$ with $a$ triangles of $Y$, so $\Gamma_2(Z)$ is also connected and $Q_2^{\mathrm{down}}(Z)$ is irreducible.

Because $Q_2^{\mathrm{down}}(Y)$ is a proper principal submatrix of $Q_2^{\mathrm{down}}(Z)$, spectral monotonicity for nonnegative irreducible matrices and Lemma~\ref{lem:discrete-join} give
\[
\q_1(Z) > \q_1(Y)=\q_0(\Cl(H_m))+a.
\]
Here $Q_0^{\mathrm{up}}(\Cl(H_m))$ is the ordinary graph signless Laplacian of $H_m$; evaluating its Rayleigh quotient on the all-ones vector gives $4|E(H_m)|/|V(H_m)|$, and hence
\begin{equation}\label{eq:sharpness-lower}
\q_1(Z)>\frac{4(m^2-2)}{2m}+a
=N-1-\frac4m.
\end{equation}

By~\eqref{eq:sharpness-homology} and the universal coefficient theorem, $\widetilde H_1(Z;\mathbb R)\ne0$. Since $Z$ is pure, Corollary~\ref{cor:pure-homology-obstruction} gives
\begin{equation}\label{eq:sharpness-upper}
\q_1(Z)<N-1.
\end{equation}

Now let $r\ge2$ and $n\ge2r+4$, and set
\[
N=n-2(r-2),\quad
m=\left\lfloor\frac{N-2}{2}\right\rfloor
=\left\lfloor\frac{n-2r+2}{2}\right\rfloor,
\quad a=N-2m-1.
\]
Then $m\ge3$ and $a\in\{1,2\}$. Starting from the $N$-vertex complex $Z$ constructed above, define
\[
X=Z*\underbrace{O_2*\cdots*O_2}_{r-2\text{ factors}}
\]
(with no extra factors when $r=2$). Since $X=\Cl(G_{m,a}\vee O_2\vee\cdots\vee O_2)$, it is an $n$-vertex flag complex, pure of dimension $r$, and $r$-down path connected by Lemma~\ref{lem:discrete-join}.
Applying the Mayer-Vietoris sequence to $Z * O_2$ and using~\eqref{eq:sharpness-homology} gives $\widetilde H_2(Z * O_2;\mathbb Z) \cong \widetilde H_1(Z;\mathbb Z) \cong \mathbb Z$, and induction yields $\widetilde H_{r-1}(X;\mathbb Z)\cong\mathbb Z$.
By Lemma~\ref{lem:discrete-join}, we also have $\q_{r-1}(X)=\q_1(Z)+ 2(r-2)$.
Combining~\eqref{eq:sharpness-lower} and~\eqref{eq:sharpness-upper} we establishes~\eqref{eq:pure-sharpness}.
For fixed $r$, the error $4/m$ tends to zero as $n\to\infty$, proving the last claim.
\end{proof}

This construction provides an asymptotic estimate for a natural extremal problem under a lower-dimensional homology constraint. For $r\ge2$ and $1\le k<r$, define (whenever the class is nonempty)
\[
M_{r,k}(n)=\max \left\{\q_{r-1}(X):
\begin{array}{l}
X\text{ is an }n\text{-vertex pure }r\text{-dimensional flag complex},\\
\Gamma_r(X)\text{ is connected, and }
\widetilde H_k(X;\mathbb R)\ne0
\end{array}\right\}.
\]
Since there are only finitely many complexes on $n$ vertices, Corollary~\ref{cor:pure-homology-obstruction} gives $M_{r,k}(n)<n-1$.
For $k=r-1$ and $n\ge2r+4$, Theorem~\ref{thm:pure-sharpness} yields
\begin{equation}\label{eq:homological-extremum-asymptotic}
0<n-1-M_{r,r-1}(n)
\le\frac{4}{\left\lfloor(n-2r+2)/2\right\rfloor}
=O_r(n^{-1}).
\end{equation}

\begin{problem}\label{prob:lower-homology-extremum}
Determine $M_{r,k}(n)$ and characterize the extremal complexes.
In particular, determine $n-1-M_{r,r-1}(n)$ and whether the
construction in Theorem~\ref{thm:pure-sharpness} can be improved.
\end{problem}

The estimate~\eqref{eq:homological-extremum-asymptotic} shows that this positive gap is $O_r(n^{-1})$, leaving open a matching lower bound; even for $r=2$ and $k=1$, determining its order of magnitude or exact value remains open.

\end{document}